\documentclass[10pt]{article}

\usepackage{mathtools}
\usepackage{amssymb}
\usepackage{amsthm}
\usepackage{amssymb}
\usepackage{tikz}
\usepackage{cancel}
\usepackage{amsmath}
\usepackage{amsthm}
\usepackage{comment}
\usepackage{enumitem}

\usepackage{lineno}  

\usepackage{ulem}

\def\0{\emptyset}

\newtheorem{Theorem}{Theorem}[section]

\newtheorem{Claim}{Claim}

\newtheorem{Corollary}[Theorem]{Corollary}
\newtheorem{Definition}[Theorem]{Definition}

\newtheorem{Lemma}[Theorem]{Lemma}

\newtheorem{Observation}[Theorem]{Observation}

\usepackage{algorithm,algcompatible,amsmath}
\usepackage{algpseudocode}
\algnewcommand\INPUT{\item[\textbf{Input:}]}%
\algnewcommand\OUTPUT{\item[\textbf{Output:}]}%

\usepackage{color}
\usepackage{CJK}

\begin{document}

\title{Edge-Size Conditions for Rainbow Hamiltonian Properties in Balanced Bipartite Graph Systems}

\author{
	Run Zou$^1$
	\hspace{1.5cm}
	Lihua You$^{1,2}$
	\hspace{1.5cm}
	Xiaoxue Zhang$^1$
}

\date{}
\maketitle

\footnotetext[1]{School of Mathematical Sciences,
	South China Normal University, Guangzhou, 510631,
	P. R. China.}

\footnotetext[2]{Key Laboratory of Mathematical Foundation
	and Computation in Nonlinear Sciences of Guangdong
	Higher Education Institutes, South China Normal University.}

\footnotetext[3]{Corresponding author: Lihua You.
	E-mail: {\tt zourun163163@163.com} (R. Zou),
	{\tt zhang\_xx1209@163.com} (X. Zhang),
	{\tt ylhua@scnu.edu.cn} (L. You).}

\date{}
\maketitle

\begin{abstract}
We study edge-size conditions for rainbow Hamiltonian paths and Hamiltonian 
connectivity in balanced bipartite graph collections.
 Let \(\mathcal{G}=\{G_1,G_2,\ldots,G_{2n-1}\}\) be a 
collection of not necessarily distinct bipartite graphs 
with the same bipartition \(V=X\cup Y\), where \(|X|=|Y|=n\). A 
path is called rainbow in \(\mathcal G\) if its edges are chosen from distinct members of \(\mathcal G\).

For \(n\geq3\), we study the existence of a rainbow Hamiltonian
path under two edge-size conditions. We assume that each \(G_i\)
has at least \(n^2-2n+2\) edges when some member is connected,
or at least \(n^2-n\) edges without any connectivity assumption.
For \(n\geq2\), we study rainbow Hamiltonian connectivity when
each \(G_i\) has at least \(n^2-n+1\) edges. In all three cases, we characterize
all exceptional collections.
\end{abstract}

{\small
}

\vskip 0.35cm

\section{Introduction}

A Hamiltonian path in a graph $G$ is a path containing
all vertices of $G$. Let $e(G)=|E(G)|$ denote the number
of edges of $G$. Finding sufficient conditions for the
existence of a Hamiltonian path is a classical problem
in graph theory. Such conditions have been studied using
degree conditions, degree-sum conditions, edge-size
conditions, and spectral-radius conditions. More recently,
these problems have also been considered in the setting
of graph collections.

Throughout this paper, all graphs are finite and simple.
For a positive integer $n$, let $[n]=\{1,2,\ldots,n\}$.
Let $\mathbf{G}=\{G_1,\ldots,G_s\}$ be a collection
of not necessarily distinct graphs on the same vertex set $V$. 
A graph $H$ with $V(H)\subseteq V$ is a
{\bf partial transversal} of $\mathcal G$ if there
exists an injection $\phi:E(H)\to[s]$ such that
$e\in E(G_{\phi(e)})$ for every $e\in E(H)$.
If $|E(H)|=s$, then $H$ is called a {\bf transversal}
of $\mathcal G$. Thus, $H$ is {\bf rainbow} in
$\mathcal G$ if and only if it is a partial transversal.
In particular, when $s=|V|-1$, a Hamiltonian path
on $V$ is rainbow in $\mathcal G$ if and only if
it is a transversal.

The study of rainbow structures in graph collections
has attracted considerable attention. In 2020,
Joos and Kim~\cite{JoosKim2020} proved a rainbow
version of Dirac's theorem, while Aharoni et al.
\cite{Aharoni2020} obtained a rainbow version of
Mantel's theorem. For rainbow Hamiltonian paths,
Li, Li and Li~\cite{LiLiLi2023} established a
degree-sum condition. He, Li and Feng~\cite{HeLiFeng2024}
studied spectral conditions for this problem.
More recently, Cheng, Sun, Wang and Wei
~\cite{ChengSunWangWei2026} obtained minimum degree
conditions for rainbow Hamiltonian paths and cycles.

Edge-size conditions have also been studied.
For a single graph of order $n\geq5$, Fiedler and
Nikiforov~\cite{FiedlerNikiforov2010} proved that
$e(G)\geq\binom{n-1}{2}$ guarantees a Hamiltonian
path unless $G\cong K_{n-1}\cup K_1$.
Ning and Ge~\cite{NingGe2015} obtained another
edge-size condition under the assumption
$\delta(G)\geq1$: if $n\geq4$ and
$e(G)\geq\binom{n-2}{2}+2$, then $G$ contains
a Hamiltonian path unless it belongs to a family
of exceptional graphs described in their paper.

For graph collections, Liu, Zhang and Wang
~\cite{LiuZhangWang2025} studied edge-size conditions
for rainbow Hamiltonian paths when every member is
connected. Zhang and You~\cite{ZhangYou2026}
further considered the case in which at least one
member is connected, as well as the case without
any connectivity assumption. To describe their
results, let $\mathcal F=\{F_1,\ldots,F_{N-1}\}$
be a collection of graphs of order $N$ on the same
vertex set, where members may coincide. For
vertex-disjoint graphs $F$ and $H$, their join
$F\vee H$ is obtained from $F\cup H$ by adding
all edges between $V(F)$ and $V(H)$. We use
$tK_1$ to denote the graph consisting of $t$
isolated vertices.
Zhang and You proved that if
$
e(F_i)>\binom{N-2}{2}+2
$
for every $i\in[N-1]$, and at least one member
is connected, then $\mathcal F$ contains a
rainbow Hamiltonian path unless $N=6$ and all
members are identical to a graph isomorphic to
$K_2\vee4K_1$, or $N=8$ and all members are
identical to a graph isomorphic to $K_3\vee5K_1$.
They also proved that, without any connectivity
assumption, the condition
$
e(F_i)\geq\binom{N-1}{2}
$
for every $i\in[N-1]$ guarantees a rainbow
Hamiltonian path unless all members are identical
to $K_{N-1}\cup K_1$, or $N=4$ and all members
are identical to $K_{1,3}$.

These results concern general graph collections.
However, they do not directly provide useful
edge-size conditions for balanced bipartite graph
collections. Indeed, a balanced bipartite graph
with $n$ vertices in each part has at most $n^2$
edges. Substituting $N=2n$ into the connected-member
bound above gives
$
e(F_i)>\binom{2n-2}{2}+2,
$
which exceeds $n^2$ for $n\geq4$. Similarly,
the bound without a connectivity assumption becomes
$
e(F_i)\geq\binom{2n-1}{2}>n^2
$
for $n\geq3$. Thus, these general results do not
yield nontrivial edge-size conditions in the
balanced bipartite setting for these ranges.
This motivates us to study edge-size conditions
that take the bipartite structure into account.

We now turn to balanced bipartite graph collections.
Let $V=X\cup Y$ be a bipartition with
$|X|=|Y|=n$. For a graph $G$, let $A(G)$ denote
its adjacency matrix and let $\lambda(G)$ denote
its spectral radius. For a single balanced bipartite
graph, Li and Ning~\cite{LiNing2017} obtained a
sharp spectral condition for the existence of a
Hamiltonian path. In particular, if $n\geq4$ and
$
\lambda(G)\geq\sqrt{n(n-1)},
$
then $G$ contains a Hamiltonian path unless
$G\cong K_{n-1,n}\cup K_1$.
For balanced bipartite graph collections, He and
Lu~\cite[Theorem~4]{HeLu2026} obtained the same
spectral condition for $n\geq4$. Chen, Liu and
Yuan~\cite[Theorem~1.3]{ChenLiuYuan2026} established
the same conclusion for all $n\geq2$. Thus, the
spectral condition for a single balanced bipartite
graph has been extended to collections of
$2n-1$ balanced bipartite graphs.

Other Hamiltonian properties of bipartite graph
collections have also been investigated. Bradshaw
~\cite{Bradshaw2021} studied transversal cycles
and bipancyclicity under minimum degree conditions.
Hu, Li, Li and Xu~\cite{HuLiLiXu2024} considered
vertex-bipancyclicity. Ma, You and Zhang
~\cite{MaYouZhang2026} obtained minimum degree
conditions for transversal Hamiltonian paths and
Hamiltonian connectivity in balanced bipartite
graph collections.

More recently, You, Zhang and Zhao
~\cite{YouZhangZhao2026} studied edge-size conditions
for rainbow bipancyclicity. A collection
$\mathcal H=\{H_1,\ldots,H_{2n}\}$ of balanced
bipartite graphs with a common bipartition
$(X,Y)$, where $|X|=|Y|=n$, is called
{\bf rainbow bipancyclic} if it contains a
rainbow cycle of every even length from $4$ to
$2n$. Let $B_n^1$ denote the graph obtained from
$K_{n,n}$ by deleting all edges of a subgraph
isomorphic to $K_{n-1,1}$. You, Zhang and Zhao
proved that if
$
e(H_i)\geq n^2-n+1
$
for every $i\in[2n]$, then $\mathcal H$ is
rainbow bipancyclic unless all members are
identical to $B_n^1$.

This result also gives a sufficient edge-size
condition for rainbow Hamiltonian paths in
collections of $2n-1$ balanced bipartite graphs.
Indeed, given such a collection, we may add
$K_{n,n}$ as an additional member. The resulting
collection has $2n$ members and satisfies the
above edge-size condition. Since one member is
$K_{n,n}$, the exceptional case cannot occur.
Hence the enlarged collection contains a rainbow
Hamiltonian cycle. Deleting the edge assigned to
the added $K_{n,n}$ gives a rainbow Hamiltonian
path in the original collection. Consequently,
the condition
\[
e(G_i)\geq n^2-n+1
\]
for every $i\in[2n-1]$ guarantees a rainbow
Hamiltonian path.

The preceding results provide spectral and
edge-size conditions for rainbow Hamiltonian
paths in balanced bipartite graph collections.
However, sharp edge-size conditions under different
connectivity assumptions, as well as conditions
for rainbow Hamiltonian connectivity, require
further investigation. In this paper, we address
these questions.

For our main results, let
$\mathcal G=\{G_1,\ldots,G_{2n-1}\}$ be a
collection of bipartite graphs with common
bipartition $(X,Y)$, where $|X|=|Y|=n$.
Members may coincide. We first consider the case
in which at least one member is connected.

\begin{Theorem}\label{thm:main-connected}
	Let $n\geq3$. Suppose that some member of
	$\mathcal G$ is connected and that
	$e(G_i)\geq n^2-2n+2$ for every
	$i\in[2n-1]$. Then exactly one of the
	following holds:
	\begin{enumerate}
		\item[(i)] $\mathcal G$ contains a rainbow
		Hamiltonian path;
		\item[(ii)] $G_1=\cdots=G_{2n-1}=H$, where
		$H$ is obtained from $K_{n-2,n}$ by adding
		two leaves to the part of size $n-2$.
	\end{enumerate}
\end{Theorem}

We next remove the connectivity assumption.

\begin{Theorem}\label{thm:main-no-connectivity}
	Let $n\geq3$, and suppose that
	$e(G_i)\geq n^2-n$ for every
	$i\in[2n-1]$. Then exactly one of the
	following holds:
	\begin{enumerate}
		\item[(i)] $\mathcal G$ contains a rainbow
		Hamiltonian path;
		\item[(ii)] $G_1=\cdots=G_{2n-1}=H$, where
		$H\cong K_{n-1,n}\cup K_1$.
	\end{enumerate}
\end{Theorem}

The first two theorems give sharp edge-size
conditions under different connectivity assumptions.
The exceptional graph in Theorem~\ref{thm:main-connected}
has exactly $n^2-2n+2$ edges, while the exceptional
graph in Theorem~\ref{thm:main-no-connectivity}
has exactly $n^2-n$ edges. Thus, increasing the
respective edge bounds by one guarantees a rainbow
Hamiltonian path. In particular, without a
connectivity assumption, the sufficient bound is
$n^2-n+1$. If at least one member is connected,
this bound can be reduced to $n^2-2n+3$.
The connectivity assumption therefore lowers
the sufficient bound by $n-2$ edges in each member.

Theorem~\ref{thm:main-no-connectivity} also implies
the known spectral condition for rainbow Hamiltonian
paths when $n\geq3$. Indeed, since the spectrum of
a bipartite graph is symmetric about zero, we have
\[
2\lambda(G)^2
\leq\operatorname{tr}(A(G)^2)
=2e(G).
\]
Thus, $\lambda(G)\geq\sqrt{n(n-1)}$ implies
$e(G)\geq n^2-n$, and the conclusion follows
from Theorem~\ref{thm:main-no-connectivity}.
The edge-size condition is strictly weaker than
the spectral condition. 

Finally, we consider rainbow Hamiltonian
connectivity. Since the endpoints of a Hamiltonian
path in a balanced bipartite graph belong to
different partite sets, we say that $\mathcal G$
is {\bf rainbow Hamiltonian-connected} if, for
every $x\in X$ and $y\in Y$, there is a rainbow
Hamiltonian path joining $x$ and $y$.

\begin{Theorem}\label{thm:main-Hamilton-connected}
	Let $n\geq2$, and suppose that
	$e(G_i)\geq n^2-n+1$ for every
	$i\in[2n-1]$. Then exactly one of the
	following holds:
	\begin{enumerate}
		\item[(i)] $\mathcal G$ is rainbow
		Hamiltonian-connected;
		\item[(ii)] $G_1=\cdots=G_{2n-1}=H$, where
		$H$ has one of the following forms:
		\begin{enumerate}
			\item[(a)] $H$ is obtained from
			$K_{n-1,n}$ by adding a leaf to the
			part of size $n-1$;
			\item[(b)] $n=3$, and $H$ is obtained
			from $K_{3,3}$ by deleting two
			vertex-disjoint edges.
		\end{enumerate}
	\end{enumerate}
\end{Theorem}

The edge bound in the last theorem is the same
as the bound obtained by You, Zhang and Zhao for
rainbow bipancyclicity in a collection of $2n$
members. However, our theorem concerns a
collection of $2n-1$ members and guarantees a
rainbow Hamiltonian path for every prescribed
pair of endpoints in opposite parts. The
exceptional graph in (a) is isomorphic to
$B_n^1$.
In all three theorems, the exceptional case occurs
only when all members are identical. Thus, under
the hypotheses of any of these theorems, if two
members have different edge sets, then conclusion
(i) holds.

Section~2 introduces the bipartite Kelmans
operation and the preliminary results used in
our proofs. Section~3 proves the three main
theorems.


\section{Bipartite Kelmans Operations and Preliminary Results}
In this section, we introduce the bipartite Kelmans operation. We also give
some useful lemmas. These lemmas will be used in the proofs of our main results.

Throughout this section, let
\[
X=\{x_1,x_2,\ldots,x_n\},\qquad
Y=\{y_1,y_2,\ldots,y_n\}.
\]
All bipartite graphs $G$ considered below have the same bipartition
$V(G)=X\cup Y$, where $|X|=|Y|=n$.
For a graph $G$ and an edge $e\notin E(G)$,
let $G+e$ denote the graph obtained by adding $e$ to $G$.
For $F\subseteq E(G)$, let $G-F$ denote the graph
obtained by deleting all edges in $F$.
For $S\subseteq V(G)$, let $G-S$ denote the graph
obtained by deleting all vertices in $S$ and their
incident edges.
For a subgraph $H$ of $K_{n,n}$, an edge in
$E(K_{n,n})\setminus E(H)$ is called a missing edge of $H$.
For a vertex $v\in V(G)$, let $N_G(v)$ and
$d_G(v)=|N_G(v)|$ denote its neighborhood and degree,
respectively. We also write
$N_G[v]=N_G(v)\cup\{v\}$ for the closed neighborhood
of $v$. For two vertices $u,v$ in the same
component of $G$, let $d_G(u,v)$ denote the distance
between them.

\begin{Definition}
	Let $u,v$ be two distinct vertices of a graph $G$.
	The Kelmans operation $\mathcal{K}_{u,v}$ on $G$
	produces a new graph $\mathcal{K}_{u,v}(G)$ by
	deleting all edges $vz$ with
	$z\in N_G(v)\setminus N_G[u]$ and adding all edges
	$uz$ for the same vertices $z$.
\end{Definition}

When $G$ is a bipartite graph with bipartition
$X\cup Y$, if $u$ and $v$ belong to the same part,
then $\mathcal{K}_{u,v}(G)$ is still a bipartite graph with
the same bipartition. In this case, we call
$\mathcal{K}_{u,v}(G)$ a {\bf bipartite Kelmans operation}.

For a collection of graphs
$\mathcal G=\{G_1,G_2,\ldots,G_n\}$ on the same
vertex set $V$, we apply the same operation to
every graph in $\mathcal G$, and write
\[
\mathcal K_{u,v}(\mathcal G)
=
\{\mathcal K_{u,v}(G_1),\mathcal K_{u,v}(G_2),\ldots,\mathcal K_{u,v}(G_n)\}.
\]

\begin{Observation}\label{obs:kelmans-properties}
	Let $G$ be a bipartite graph with bipartition $X\cup Y$.
	Let $u,v$ be two distinct vertices in the same part, and
	let $z$ be a vertex in the other part. Then the following
	statements hold.
\begin{enumerate}
\item $e(\mathcal{K}_{u,v}(G))=e(G)$.
\item If $vz\in E(\mathcal{K}_{u,v}(G))$, then $uz\in E(\mathcal{K}_{u,v}(G))$.
\item If $uz,vz\in E(\mathcal{K}_{u,v}(G))$, then $uz,vz\in E(G)$.
\item If $uz,vz\notin E(\mathcal{K}_{u,v}(G))$, then $uz,vz\notin E(G)$.
\item If $uz\in E(\mathcal{K}_{u,v}(G))$ and $vz\notin E(\mathcal{K}_{u,v}(G))$,
then exactly one of $uz,vz$ belongs to $E(G)$.
\end{enumerate}
\end{Observation}

Zhang and You~\cite{ZhangYou2026} proved that a
Kelmans operation preserves connectivity if and only if
the two vertices are at distance at most two.
Since two distinct vertices in the same part of a
bipartite graph have even distance, we obtain the
following corollary.

\begin{Corollary}\label{cor:bipartite-kelmans-connectivity}
	Let $G$ be a connected bipartite graph, and let $u,v$
	be two distinct vertices in the same part of $G$.
	Then $\mathcal K_{u,v}(G)$ is connected if and only if
	$d_G(u,v)=2$.
\end{Corollary}

\begin{Definition}
A bipartite graph $G$ is called bi-shifted if
\[
\mathcal{K}_{x_a,x_b}(G)=G\quad\text{and}\quad
\mathcal{K}_{y_a,y_b}(G)=G
\]
for all $1\le a<b\le n$.
A bipartite graph collection is called bi-shifted if each
graph in the collection is bi-shifted.
\end{Definition}

He and Lu~\cite{HeLu2026} established the following
edge property for shifted bipartite graphs
(Observation 6). They also observed that repeated
bipartite shifts eventually produce a shifted graph.
For completeness, we include a proof of the
corresponding statement for bipartite graph
collections.

\begin{Observation}
\label{obs:shifted}
Let $G$ be a bi-shifted graph. If $x_a y_b\in E(G)$, then
\[
x_i y_j\in E(G)
\quad\text{for all }1\le i\le a\text{ and }1\le j\le b.
\]
Moreover, every bipartite graph collection can be transformed into
a bi-shifted collection by finitely many bipartite Kelmans operations.
\end{Observation}

\begin{proof}
	We first prove the first statement.
	Suppose that $x_a y_b\in E(G)$.
	Since $G$ is bi-shifted, we have
	$\mathcal{K}_{x_i,x_a}(G)=G$ for every $i<a$.
	If $x_i y_b\notin E(G)$, then the bipartite
	Kelmans operation $\mathcal{K}_{x_i,x_a}$
	moves the edge $x_a y_b$ to $x_i y_b$.
	This implies that
	$\mathcal{K}_{x_i,x_a}(G)\neq G$,
	a contradiction.
	Hence $x_i y_b\in E(G)$ for every $i\leq a$.
	Similarly, since $G$ is bi-shifted, we have
	$\mathcal{K}_{y_j,y_b}(G)=G$ for every $j<b$.
	Thus, $x_i y_j\in E(G)$ for every $j\leq b$.
	This proves the first statement.
	
	We now prove the second statement.
	Let $\mathcal{G}=\{G_1,\ldots,G_m\}$
	be a collection of bipartite graphs
	with common bipartition $(X,Y)$,
	where $X=\{x_1,\ldots,x_n\}$ and
	$Y=\{y_1,\ldots,y_n\}$.
	Define
	\[
	\Phi(\mathcal{G})
	=\sum_{t=1}^{m}
	\sum_{x_p y_q\in E(G_t)}(p+q).
	\]
If $\mathcal G$ is not bi-shifted, then there
exist indices $1\leq a<b\leq n$ and a graph
$G_t$ such that either
$\mathcal K_{x_a,x_b}(G_t)\neq G_t$ or
$\mathcal K_{y_a,y_b}(G_t)\neq G_t$.
If $\mathcal K_{x_a,x_b}(G_t)\neq G_t$, replace
$\mathcal G$ by $\mathcal K_{x_a,x_b}(\mathcal G)$.
Otherwise, replace $\mathcal G$ by
$\mathcal K_{y_a,y_b}(\mathcal G)$.
Since every moved edge goes from a vertex
with a larger index to one with a smaller
index, the contribution of each graph to
	$\Phi(\mathcal{G})$ does not increase.
	Moreover, the contribution of $G_t$ strictly
	decreases. Hence, $\Phi(\mathcal{G})$ strictly
	decreases after each operation.
	Since $\Phi(\mathcal{G})$ is a nonnegative
	integer, this process terminates after
	finitely many steps.
When the process stops, every member $G_i$ satisfies
$\mathcal K_{x_a,x_b}(G_i)=G_i$ and $\mathcal K_{y_a,y_b}(G_i)=G_i$
for all $1\leq a<b\leq n$.
Hence, the resulting collection is bi-shifted.
\end{proof}

We next use the following result of He, Li and Feng~\cite{HeLiFeng2024},
which was also stated as Theorem 2.1 by Zhang and You~\cite{ZhangYou2026}.
\begin{Theorem}[\cite{HeLiFeng2024}]
	\label{thm:kelmans-lift}
	Let $\mathcal G=\{G_1,\ldots,G_{n-1}\}$ be a collection
	of graphs on the same vertex set $[n]$, and let $x<y$
	be two vertices in $[n]$.
	If $\mathcal K_{x,y}(\mathcal G)$ contains a rainbow
	Hamiltonian path, then so does $\mathcal G$.
\end{Theorem}

The following lemma shows that a bipartite graph
collection with a connected member can be
transformed into a bi-shifted collection while
preserving the connectivity of that member.

\begin{Lemma}
\label{lem:connected-shift}
Let $\mathcal G=\{G_1,\ldots,G_{2n-1}\}$ be a collection of bipartite
graphs with the same bipartition $X\cup Y$. Suppose that $G_1$
is connected. Then there is a finite sequence of bipartite Kelmans
operations that transforms $\mathcal G$ into a bi-shifted collection
$\mathcal G^*=\{G_1^*,\ldots,G_{2n-1}^*\}$ such that
$
d_{G_1^*}(x_1)=d_{G_1^*}(y_1)=n.
$
Moreover, $G_1$ remains connected after each operation.
\end{Lemma}

\begin{proof}
	Throughout the proof, $\mathcal G$ denotes the
	current collection, and $G_1$ denotes its first graph.
	
	We first make $x_1$ adjacent to every vertex of $Y$.
	If $d_{G_1}(x_1)<n$, then there exists a vertex
	$y\in Y$ such that $x_1y\notin E(G_1)$.
	Since $G_1$ is connected, there is a shortest
	path $P$ from $x_1$ to $y$.
	As $G_1$ is bipartite and $x_1y\notin E(G_1)$,
	the length of $P$ is at least three.
	Let $x_1,y_c,x_a,y_b$ be the first four
	vertices of $P$.
	Apply $\mathcal K_{x_1,x_a}$ to every graph in
	$\mathcal G$. This operation adds $x_1y_b$ to
	$G_1$, so the degree of $x_1$ strictly increases.
	Since $d_{G_1}(x_1,x_a)=2$, Corollary
	\ref{cor:bipartite-kelmans-connectivity}
	guarantees that $G_1$ remains connected.
	Repeating this operation, we obtain
	$d_{G_1}(x_1)=n$.
	
	We next make $y_1$ adjacent to every vertex of $X$.
	If $x_a y_1\notin E(G_1)$, then $x_a$ has a neighbor
	$y_b$ because $G_1$ is connected.
	Since $x_1$ is adjacent to every vertex of $Y$,
	we have $d_{G_1}(y_1,y_b)=2$.
	Apply $\mathcal K_{y_1,y_b}$ to every graph in
	$\mathcal G$. This operation adds $x_a y_1$ to
	$G_1$, so the degree of $y_1$ strictly increases.
	Moreover, since $x_1$ is adjacent to both $y_1$
	and $y_b$, the edge $x_1y_b$ is not moved.
	Thus, $d_{G_1}(x_1)=n$ is preserved.
	By Corollary
	\ref{cor:bipartite-kelmans-connectivity},
	$G_1$ also remains connected.
	After finitely many steps, we obtain
	$
	d_{G_1}(x_1)=d_{G_1}(y_1)=n.
	$
	
	Finally, continue applying bipartite Kelmans operations,
	always moving edges from vertices with larger indices
	to vertices with smaller indices, until the collection
	becomes bi-shifted. By Observation
	\ref{obs:shifted}, this process terminates after
	finitely many steps.
	Since $x_1$ and $y_1$ have the smallest indices in
	their respective parts, neither of them is a source
	vertex in these operations. Moreover, both are already
	adjacent to every vertex in the opposite part, so no
	new edge can be transferred to either of them.
	Hence their incident edges remain unchanged.
	Consequently, any two distinct vertices
	in the same part of the first graph have a common
	neighbor, namely $y_1$ for vertices in $X$ and
	$x_1$ for vertices in $Y$. Thus, their distance
	is two. By Corollary
	\ref{cor:bipartite-kelmans-connectivity},
	the first graph remains connected throughout
	this final process.
\end{proof}

We also need a simple result on disconnected bipartite graphs.

\begin{Lemma}
\label{lem:disconnected}
Let $n\ge3$, and let $G$ be a disconnected balanced bipartite
graph with bipartition $X\cup Y$. Then
$e(G)\le n^2-n$.
Equality holds if and only if $G\cong K_{n,n-1}\cup K_1$.
\end{Lemma}

\begin{proof}
If $G$ has an isolated vertex, then
$e(G)\le n(n-1)=n^2-n$.
Equality holds only if $G$ has exactly one isolated vertex
and all possible edges not incident with this vertex are present.
In this case, $G\cong K_{n,n-1}\cup K_1$.

Now suppose that $G$ has no isolated vertex.
Since $G$ is disconnected, we can choose one component with
$a$ vertices in $X$ and $b$ vertices in $Y$, where
$1\le a,b\le n-1$. No edge joins this component to the other
vertices. Therefore,
\[
\begin{aligned}
e(G)
&\le ab+(n-a)(n-b)\\
&\le (n-1)^2+1\\
&<n^2-n,
\end{aligned}
\]
where the last inequality holds for $n\ge3$.
This completes the proof.
\end{proof}

\section{Proofs of the main results}
\label{sec:proof-connected}

In this section, we prove our three main theorems.
We first characterize the collections that contain no
rainbow Hamiltonian path when at least one member is
connected. We next consider the same problem without
assuming that any member is connected.
Finally, we characterize the collections that are not
rainbow Hamiltonian-connected.
Throughout this section, write
\[
X=\{x_1,\ldots,x_n\},\qquad
Y=\{y_1,\ldots,y_n\}.
\]
\subsection{Proof of Theorem~\ref{thm:main-connected}}

\begin{proof}
	Suppose that $\mathcal G$ contains no rainbow Hamiltonian
	path. We shall show that {\rm (ii)} holds.
	Without loss of generality, assume that $G_1$ is connected.
	By Lemma~\ref{lem:connected-shift}, there is a sequence of
	bipartite Kelmans operations that transforms $\mathcal G$
	into a bi-shifted collection
	$\mathcal G^*=\{G_1^*,\ldots,G_{2n-1}^*\}$ such that
	$d_{G_1^*}(x_1)=d_{G_1^*}(y_1)=n$.
	By Theorem~\ref{thm:kelmans-lift}, none of the collections
	obtained in this process contains a rainbow Hamiltonian path.
	Since each operation preserves the number of edges, we have
	$e(G_i^*)=e(G_i)\geq n^2-2n+2$ for every $i\in[2n-1]$.
	Thus each $G_i^*$ is missing at most $2n-2$ edges of $K_{n,n}$.
	
	In $K_{n,n}$, consider the Hamiltonian path
	\[
	P=y_nx_1y_{n-1}x_2\cdots y_2x_{n-1}y_1x_n.
	\]
	Let $e_j=x_jy_{n+1-j}$ for $1\leq j\leq n$ and
	$f_j=x_jy_{n-j}$ for $1\leq j\leq n-1$.
	
\begin{Claim}\label{clm:missing-path-edge}
	For every $i\in[2n-1]$,
	$
	|E(P)\setminus E(G_i^*)|\leq 1.
	$
\end{Claim}
	
\begin{proof}[Proof of Claim~\ref{clm:missing-path-edge}]
	Fix $i\in[2n-1]$. By Observation~\ref{obs:shifted},
	if $x_jy_k\notin E(G_i^*)$, then there is no edge between
	$\{x_j,\ldots,x_n\}$ and $\{y_k,\ldots,y_n\}$ in $G_i^*$.
	
	Suppose that $x_jy_{n-j}\notin E(G_i^*)$ for some
	$1\leq j\leq n-1$. Then $e(G_i^*)\leq (j-1)n+(n-j+1)(n-j-1)=n^2-(j+1)(n-j+1)\leq n^2-2n$,
which contradicts $e(G_i^*)\geq n^2-2n+2$.
	Hence $f_j\in E(G_i^*)$ for every $1\leq j\leq n-1$.
	
	Next, suppose that $x_jy_{n-j+1}\notin E(G_i^*)$
	for some $2\leq j\leq n-1$. Similarly, we have
	$n^2-2n+2\leq e(G_i^*) \leq (j-1)n+(n-j)(n-j+1)=n^2-j(n-j+1)=n^2-2n+2-(j-2)(n-j-1) \leq n^2-2n+2$.
Since equality holds throughout, we have
$(j-2)(n-j-1)=0$, which holds if and only if
$j=2$ or $j=n-1$.
	Moreover, every vertex in $\{x_1,\ldots,x_{j-1}\}$
	is adjacent to all vertices of $Y$, and every vertex
	in $\{x_j,\ldots,x_n\}$ is adjacent to all vertices
	of $\{y_1,\ldots,y_{n-j}\}$. Hence $x_jy_{n+1-j}$ is the only edge of $P$ that does not
	belong to $G_i^*$, where $x_jy_{n+1-j}$ is either $x_2y_{n-1}$
	or $x_{n-1}y_2$.
	
	Finally, suppose that neither $x_1y_n$ nor $x_ny_1$
	belongs to $G_i^*$. By Observation~\ref{obs:shifted},
	both $x_n$ and $y_n$ are isolated vertices in $G_i^*$.
	It follows that $e(G_i^*)\leq(n-1)^2<n^2-2n+2$,
	a contradiction. Thus at least one of $x_1y_n$ and $x_ny_1$
	belongs to $G_i^*$. This completes the proof of the claim.
\end{proof}

To assign the edges of $P$ to distinct members of
$\mathcal G^*$, we construct a bipartite graph
$B$ with bipartition $(E(P),[2n-1])$. An edge $e\in E(P)$
is adjacent to $i\in[2n-1]$ in $B$ if and only if
$e\in E(G_i^*)$. Clearly, $P$ is rainbow in $\mathcal G^*$
if and only if $B$ has a perfect matching.
Since $\mathcal G^*$ contains no rainbow Hamiltonian path,
$B$ has no perfect matching. By Hall's theorem, there exists
a nonempty set $S\subseteq E(P)$ such that $|N_B(S)|<|S|$.
If $|S|\geq2$, then by Claim~\ref{clm:missing-path-edge},
every member of $\mathcal G^*$ contains at least one edge
of $S$. Thus $|N_B(S)|=2n-1\geq|S|$, a contradiction.
Hence $|S|=1$ and $N_B(S)=\varnothing$. This implies that
some edge of $P$ is missing from every member of $\mathcal G^*$.
	
	Since $d_{G_1^*}(x_1)=d_{G_1^*}(y_1)=n$, both $x_1y_n$ and
	$x_ny_1$ belong to $G_1^*$. It follows from the proof of
	Claim~\ref{clm:missing-path-edge} that the common missing
	edge is either $x_2y_{n-1}$ or $x_{n-1}y_2$.
	If $x_2y_{n-1}$ is missing from every member, then the missing
	edges of each $G_i^*$ are exactly the edges between
	$\{x_2,\ldots,x_n\}$ and $\{y_{n-1},y_n\}$.
	Thus $y_{n-1}$ and $y_n$ are leaves with common neighbor
	$x_1$. Similarly, if $e_{n-1}$ is missing from every member,
	then the missing edges of each $G_i^*$ are exactly the edges
	between $\{x_{n-1},x_n\}$ and $\{y_2,\ldots,y_n\}$.
	In this case, $x_{n-1}$ and $x_n$ are leaves with common
	neighbor $y_1$. Hence $\mathcal G^*$ satisfies {\rm (ii)}.
	
Fix an arbitrary operation $\mathcal K_{u,v}$ in the above
sequence. In the following claim and its proof, let $\mathcal G$
denote the collection immediately before this operation.
As noted above, $\mathcal G$ contains no rainbow Hamiltonian path.

\begin{Claim}\label{clm:reverse-kelmans}
	If $\mathcal K_{u,v}(\mathcal G)$ satisfies {\rm (ii)},
	then so does $\mathcal G$.
\end{Claim}

\begin{proof}[Proof of Claim~\ref{clm:reverse-kelmans}]
	Suppose that $\mathcal K_{u,v}(G_i)=H$ for every
	$i\in[2n-1]$, where $H$ satisfies {\rm (ii)}.
	By symmetry, assume that the two added leaves of $H$
	lie in $X$. Label them $x_1,x_2$, and write
	$N_H(x_1)=\{y_p\}$, $N_H(x_2)=\{y_q\}$,
	where $p,q\in[n]$ are not necessarily distinct.
	Thus every vertex of $X\setminus\{x_1,x_2\}$ is
	adjacent to every vertex of $Y$ in $H$.
	
	Let $J$ be the bipartite graph on $X\cup Y$ whose edges
	are those belonging to at least $n$ members of $\mathcal G$.
	We shall prove that $J$ satisfies {\rm (ii)} and that
	$G_i=J$ for every $i\in[2n-1]$.
	
	The operation $\mathcal K_{u,v}$ changes only edges
	incident with $u$ or $v$. Thus every edge of $H$
	incident with neither $u$ nor $v$ belongs to every
	$G_i$ and hence to $J$. Conversely, every such edge
	of $J$ belongs to $H$.
	Fix $i\in[2n-1]$. For each vertex $t$ in the part
	opposite to $u$ and $v$, consider the edges $ut$ and $vt$.
	We consider three cases.
	If $ut,vt\notin E(H)$, then
	$ut,vt\notin E(G_i)$ and $ut,vt\notin E(J)$.
	If $ut,vt\in E(H)$, then
	$ut,vt\in E(G_i)$ and $ut,vt\in E(J)$.
	Finally, suppose that $H$ contains exactly one of
	$ut$ and $vt$. Then every member of $\mathcal G$
	contains exactly one of these two edges. Since
	$\mathcal G$ has $2n-1$ members, one of $ut$ and $vt$
	belongs to at least $n$ members, while the other
	belongs to at most $n-1$ members. By the definition
	of $J$, exactly one of these two edges belongs to $J$.
	Thus, for every such $t$, the graphs $G_i$, $J$ and
	$H$ contain the same number of edges among $ut$ and $vt$.
	Thus,
	\[
	e(G_i)=e(J)=e(H)
	\quad\text{for every }i\in[2n-1].
	\]

Since $N_H(v)\subseteq N_H(u)$ and $d_H(v)\geq1$,
the vertices $u$ and $v$ have a common neighbor in $H$.
Thus at most $n-1$ vertices in the opposite part are
adjacent to exactly one of $u$ and $v$ in $H$.
Each such vertex contributes at most one edge to $J$
that does not belong to every member of $\mathcal G$.
Consequently,
\[
\left|E(J)\setminus
\bigcap_{j=1}^{2n-1}E(G_j)\right|\leq n-1.
\]

We show that $J$ has no Hamiltonian path and that
$J+e$ has no Hamiltonian path for every
$e\in E(G_i)\setminus E(J)$ and $i\in[2n-1]$.
Suppose, to the contrary, that there exists a
Hamiltonian path $P'$ in $J$ or in $J+e$ for some
$e\in E(G_i)\setminus E(J)$.

First suppose that $P'$ is contained in $J$.
Let $q$ be the number of edges of $P'$ that do not
belong to every member of $\mathcal G$.
By the preceding bound, $q\leq n-1$.
Each of these $q$ edges belongs to at least $n$
members of $\mathcal G$. We can assign them
successively to distinct members. Indeed, at each
step, at most $q-1\leq n-2$ members have already
been used, while at least $n$ members contain the
edge under consideration.
The remaining $2n-1-q$ edges of $P'$ belong to
every member of $\mathcal G$. Since exactly
$2n-1-q$ members remain unused, we can assign
these edges arbitrarily to them. This gives a
rainbow Hamiltonian path in $\mathcal G$,
a contradiction.

Now suppose that $P'$ is a Hamiltonian path in
$J+e$ and contains $e$, where
$e\in E(G_i)\setminus E(J)$.
Assign $e$ to $G_i$ first.
Let $q$ be the number of edges of $P'-e$ that do
not belong to every member of $\mathcal G$.
Again, $q\leq n-1$.
Each of these $q$ edges belongs to at least $n$
members of $\mathcal G$, and hence to at least
$n-1$ members among those other than $G_i$.
We can therefore assign them successively to
distinct members other than $G_i$. Indeed, at each
step, at most $q-1\leq n-2$ members have already
been used, while at least $n-1$ members contain
the edge under consideration.
The remaining $2n-2-q$ edges of $P'-e$ belong to
every member of $\mathcal G$. Since exactly
$2n-2-q$ members remain unused, we can assign
these edges arbitrarily to them. This again gives
a rainbow Hamiltonian path in $\mathcal G$,
a contradiction.
	
	We now show that $J$ satisfies {\rm (ii)}.
	If $u,v\in Y$, then $d_J(x)=d_H(x)$ for every $x\in X$,
	since the number of edges from $x$ to $\{u,v\}$ is
	preserved. Hence $d_{J}(x_1)=d_{J}(x_2)=1$,
	and every vertex of $X\setminus\{x_1,x_2\}$ has degree
	$n$. Thus $J$ satisfies {\rm (ii)}.
	
	Suppose that $u,v\in X$. If $d_H(u)=d_H(v)$, then
	$N_H(u)=N_H(v)$, since $N_H(v)\subseteq N_H(u)$.
	Thus, for every $t\in Y$, either $ut,vt\in E(H)$ or
	$ut,vt\notin E(H)$. By Observation~\ref{obs:kelmans-properties},
 $ut,vt\in E(J)$
	if and only if $ut,vt\in E(H)$. Since all other edges
	are unchanged by $\mathcal K_{u,v}$, we obtain $J=H$.
	Consequently, $J$ satisfies {\rm (ii)}.

	It remains to consider the case
	$d_H(u)=n$ and $d_H(v)=1$. Since $v$ is one of the
	two added leaves of $H$, we may assume that $v=x_2$.
	By relabeling the vertices of $X\setminus\{x_1,x_2\}$,
	we may also assume that $u=x_3$.
	
	By the definition of $J$, both $x_2y_q$ and $x_3y_q$
	belong to $J$, and every vertex of $Y\setminus\{y_q\}$
	is adjacent to exactly one of $x_2$ and $x_3$ in $J$.
	Hence $d_J(x_2)+d_J(x_3)=2+(n-1)=n+1$.
	If $(d_J(x_2),d_J(x_3))=(1,n)$ or $(n,1)$,
	then $J$ satisfies {\rm (ii)}.
	
	We may therefore assume that
	$d_J(x_2)\geq2$ and $d_J(x_3)\geq2$.
	If $y_p\neq y_q$, then exactly one of $x_2$ and
	$x_3$ is adjacent to $y_p$ in $J$.
	If $x_3y_p\in E(J)$, choose
	$y_k\in N_J(x_2)\setminus\{y_q\}$.
	Then $y_k\neq y_p$, and
	$x_1y_px_3y_qx_2y_k$ is a path in $J$.
	If $x_2y_p\in E(J)$, choose
	$y_k\in N_J(x_3)\setminus\{y_q\}$.
	Then $y_k\neq y_p$, and
	$x_1y_px_2y_qx_3y_k$ is a path in $J$.
	In either case, the path extends to a Hamiltonian
	path in $J$, since every vertex of
	$X\setminus\{x_1,x_2,x_3\}$ is adjacent to all
	vertices of $Y$. This contradicts the preceding
	paragraph.
	
	Hence $y_p=y_q$. Suppose first that $n\geq4$.
	Then $d_J(x_2)+d_J(x_3)=n+1\geq5$.
	Thus one of $x_2,x_3$ has degree at least three.
	Let $a$ be such a vertex, and let $b$ be the other
	vertex. Since $d_J(b)\geq2$, we can choose
	$z_2\in N_J(b)\setminus\{y_p\}$ and distinct
	$z_3,z_4\in N_J(a)\setminus\{y_p\}$.
	Since every vertex of $Y\setminus\{y_p\}$ is
	adjacent to exactly one of $x_2,x_3$ in $J$,
	the vertices $z_2,z_3,z_4$ are pairwise distinct.
	Choose $x_4\in X\setminus\{x_1,x_2,x_3\}$.
	Then $x_1y_pbz_2x_4z_3az_4$ is a path in $J$.
	Since every vertex of
	$X\setminus\{x_1,x_2,x_3,x_4\}$ is adjacent to all
	vertices of $Y$, this path extends to a Hamiltonian
	path in $J$, a contradiction.
	
	Thus $n=3$. In this case,
	$X=\{x_1,x_2,x_3\}$ and
	$Y\setminus\{y_p\}=\{z_2,z_3\}$, where
	$x_2z_2,x_3z_3\in E(J)$.
	Since every vertex of $Y\setminus\{y_p\}$ is
	adjacent to exactly one of $x_2,x_3$, both
	$z_2$ and $z_3$ have degree one in $J$.
	Moreover, $y_p$ is adjacent to all three vertices
	of $X$. Thus $J$ satisfies {\rm (ii)}.
	
Since $e(G_i)=e(J)$ for every $i\in[2n-1]$,
it suffices to prove that
$E(G_i)\subseteq E(J)$ for every $i$.
Suppose, to the contrary, that
$e\in E(G_i)\setminus E(J)$ for some $i\in[2n-1]$.
By symmetry, assume that the two added leaves of $J$
lie in $X$, and denote them by $a$ and $b$.
Since every vertex of $X\setminus\{a,b\}$ is adjacent
to all of $Y$, the edge $e$ must be incident with
one of $a,b$. By interchanging $a$ and $b$ if necessary,
assume that $e$ is incident with $b$.
Let $y_a$ be the unique neighbor of $a$ in $J$.
Since $b$ has degree one in $J$ and $e\notin E(J)$,
it has exactly two neighbors in $J+e$.
If one of them is $y_a$, let $y_2$ be the other.
Then $ay_ab y_2$
is a path in $J+e$.
Otherwise, let $y_2,y_3$ be the two neighbors of $b$
in $J+e$. Choose
$c\in X\setminus\{a,b\}$.
Then $ay_acy_2by_3$
is a path in $J+e$.
In either case, the path can be extended to a
Hamiltonian path in $J+e$, since every vertex of
$X\setminus\{a,b\}$ is adjacent to all of $Y$,
and the numbers of unused vertices in the two parts
are equal. This contradicts the fact that $J+e$
has no Hamiltonian path.
Therefore, $E(G_i)\subseteq E(J)$ for every $i\in[2n-1]$.
Since $e(G_i)=e(J)$, we obtain
\[
G_1=\cdots=G_{2n-1}=J.
\]
Hence $\mathcal G$ satisfies {\rm (ii)}.
\end{proof}

Since $\mathcal G^*$ satisfies {\rm (ii)}, we can
successively apply Claim~\ref{clm:reverse-kelmans}
in reverse order to the sequence of bipartite Kelmans
operations. Hence the original collection $\mathcal G$
also satisfies {\rm (ii)}.
	
	Conversely, suppose that {\rm (ii)} holds.
	The two added leaves of $H$ must be the endpoints of
	any Hamiltonian path in $H$. This is impossible, since
	they lie in the same part, whereas the endpoints of a
	Hamiltonian path in a balanced bipartite graph lie in
	opposite parts. Hence $\mathcal G$ contains no rainbow
	Hamiltonian path.
\end{proof}

\subsection{Proof of Theorem~\ref{thm:main-no-connectivity}}

We use the following lemma of Chen, Liu and Yuan.
In their notation, $Q_n^0$ denotes the graph $K_{n,n-1}\cup K_1$.

\begin{Lemma}[{\cite[Lemma~3.2]{ChenLiuYuan2026}}]
	\label{lem:different-isolated}
	Let $n\geq 2$, and let $\mathcal G=\{G_1,\ldots,G_{2n-1}\}$
	be a collection of bipartite graphs with common bipartition $(X,Y)$,
	where $|X|=|Y|=n$. Suppose that $G_i\cong K_{n,n-1}\cup K_1$
	for every $i\in[2n-1]$. If $G_p\ne G_q$ for some $p,q\in[2n-1]$,
	then $\mathcal G$ contains a rainbow Hamiltonian path.
\end{Lemma}

\begin{proof}[\textbf{Proof of Theorem~\ref{thm:main-no-connectivity}}]
	Suppose that some member of \(\mathcal G\) is connected. Since \(n\geq 3\), we have
	$e(G_i)\geq n^2-n>n^2-2n+2$
	for every \(i\in[2n-1]\). Thus, \(\mathcal G\) satisfies the hypotheses of Theorem~\ref{thm:main-connected}. By that theorem, either \(\mathcal G\) contains a rainbow Hamiltonian path, or all members are identical to the exceptional graph \(H\), which has
	$e(H)=n(n-2)+2=n^2-2n+2$.
	The latter is impossible, since \(e(G_i)\geq n^2-n>e(H)\) for every \(i\in[2n-1]\). Therefore, \(\mathcal G\) contains a rainbow Hamiltonian path.
	
	Now suppose that every member of $\mathcal G$ is
	disconnected. By Lemma~\ref{lem:disconnected},
	$e(G_i)\leq n^2-n$
	for every $i\in[2n-1]$. Together with the hypothesis,
	this gives $e(G_i)=n^2-n$. Hence, by the equality
	case of Lemma~\ref{lem:disconnected}, each $G_i$ is
	obtained from $K_{n,n}$ by deleting all edges incident
	with a single vertex. 
	If there exist $p,q\in[2n-1]$ such that $G_p\ne G_q$,
	then Lemma~\ref{lem:different-isolated} implies that
	$\mathcal G$ contains a rainbow Hamiltonian path.
	Thus {\rm (i)} holds.
	Otherwise, all members are identical. Since each member
	has exactly one isolated vertex, they have the same
	isolated vertex. Consequently,
	\[
	G_1=\cdots=G_{2n-1}=H,
	\qquad H\cong K_{n-1,n}\cup K_1.
	\]
	Thus {\rm (ii)} holds. Moreover, the common isolated
	vertex is isolated in every member, so $\mathcal G$
	contains no rainbow Hamiltonian path.
\end{proof}

\subsection{Proof of Theorem~\ref{thm:main-Hamilton-connected}}

\begin{proof}
	Suppose that $\mathcal G$ is not rainbow Hamiltonian-connected.
	Choose $x\in X$ and $y\in Y$ such that $\mathcal G$ has no
	rainbow Hamiltonian $x,y$-path. Each member is missing at most
	$n-1$ edges of $K_{n,n}$.
	
	For $F\subseteq E(K_{n,n})$, let $I(F)$ be the set of indices
	$i$ for which $G_i$ contains an edge of $F$. Call $F$ deficient
	if $|F|\leq 2n-1$ and $|I(F)|<|F|$. By Hall's theorem, a
	Hamiltonian path is rainbow if and only if its edge set contains
	no deficient subset. Thus every Hamiltonian $x,y$-path in
	$K_{n,n}$ contains a deficient set. Each deficient set has at
	most $n-1$ edges, since some member is missing all its edges.
	
	Choose a deficient set $D$ of maximum size. We claim that $D$
	contains every inclusion-minimal deficient set. Let $F$ be such
	a set and suppose that $F\nsubseteq D$. By the minimality of $F$, we have
	$|I(D\cap F)|\geq |D\cap F|$.
	Since $I(D\cup F)=I(D)\cup I(F)$ and
	$I(D\cap F)\subseteq I(D)\cap I(F)$, we obtain
	\[
	|I(D\cup F)|
	\leq |I(D)|+|I(F)|-|I(D\cap F)|
	\leq |D\cup F|-2.
	\]
	Since $|D\cup F|\leq 2n-2$, the set $D\cup F$ is deficient
	and is larger than $D$. This proves the claim.
	
	It follows that $K_{n,n}-D$ has no Hamiltonian $x,y$-path.
	Indeed, such a path would avoid every inclusion-minimal
	deficient set and would therefore be rainbow. 
	Choose a spanning subgraph $H$ of $K_{n,n}$ that contains
	$K_{n,n}-D$ and is maximal subject to having no Hamiltonian
	$x,y$-path. Then $H$ is missing at most $n-1$ edges, and
	adding any missing edge to $H$ gives a Hamiltonian $x,y$-path.
	
	First suppose that some missing edge of $H$ is incident with
	$x$ or $y$. By symmetry, we may take a missing edge at $x$.
	Adding this edge gives a Hamiltonian path
	$a_1b_1a_2b_2\cdots a_nb_n$, where $a_1=x$ and $b_n=y$.
	The path must use the added edge, so this edge is $xb_1$.
	For each $2\leq j\leq n-1$, at least one of $xb_j$ and
	$b_1a_{j+1}$ is missing from $H$. If both were present,
	we could replace $xb_1$ and $b_ja_{j+1}$ on the path by
	$xb_j$ and $b_1a_{j+1}$ to obtain a Hamiltonian $x,y$-path
	in $H$.
	
	No edge occurs in two of these $n-2$ pairs. Together with
	$xb_1$, they account for at least $n-1$ missing edges.
	Thus $H$ is missing exactly $n-1$ edges, and every missing
	edge meets $xb_1$. The same argument applies to each missing
	edge at $x$. If $xb_1$ is the only missing edge at $x$, then
	all missing edges are incident with $b_1$. If two missing
	edges are incident with $x$, then every missing edge must meet
	both and hence must be incident with $x$. In either case, all
	$n-1$ missing edges have a common endpoint. Thus $H$ has the
	form in~{\rm (ii)(a)}.
	
	Now suppose that no missing edge of $H$ is incident with $x$
	or $y$. Let $H'=H-\{x,y\}$. Any Hamiltonian path in $H'$
	would have its endpoints in opposite parts. Since $x$ and $y$
	are adjacent to every vertex in the opposite part, this path
	would extend to a Hamiltonian $x,y$-path in $H$. Hence $H'$
	has no Hamiltonian path.
	
	If $n\geq4$, then $e(H')\geq (n-1)^2-(n-1)$. Apply
	Theorem~\ref{thm:main-no-connectivity} to $2n-3$ identical
	copies of $H'$. It follows that $H'$ is obtained from
	$K_{n-1,n-1}$ by deleting all $n-1$ edges incident with one
	vertex. These are exactly the missing edges of $H$, so $H$
	has the form in~{\rm (ii)(a)}.
	
	If $n=3$, then $H'$ is obtained from $K_{2,2}$ by deleting
	at most two edges. Deleting at most one edge leaves a
	Hamiltonian path, so exactly two edges are missing. If they
	share an endpoint, then $H$ has the form in~{\rm (ii)(a)}.
	If they are vertex-disjoint, then $H$ has the form
	in~{\rm (ii)(b)}. If $n=2$, the only possible edge of $H'$
	must be missing, which again gives~{\rm (ii)(a)}.
	
	In every case, $H$ is missing exactly $n-1$ edges. Since
	$K_{n,n}-D\subseteq H$ and $|D|\leq n-1$, we have
	$H=K_{n,n}-D$ and $|D|=n-1$.
	
	We now show that every member equals $H$. Fix $e\in D$.
	By the choice of $H$, the graph $H+e$ has a Hamiltonian
	$x,y$-path $P$. The only edge of $P$ in $D$ is $e$.
	Since $P$ is not rainbow, it contains an inclusion-minimal
	deficient set. By the claim, this set lies in $D$, so it must
	be $\{e\}$. Thus no member contains $e$. This holds for every
	$e\in D$. Each member is missing at most $n-1=|D|$ edges,
	so $G_1=\cdots=G_{2n-1}=H$.
	
	Conversely, suppose that all members are equal to $H$.
	In~{\rm (ii)(a)}, the leaf and its neighbor cannot be the
	endpoints of a Hamiltonian path, since the path must use the
	unique edge incident with the leaf. In~{\rm (ii)(b)}, let
	$x\in X$ and $y\in Y$ be the two vertices not covered by the
	deleted edges. Then $H-\{x,y\}$ consists of two vertex-disjoint
	edges and has no Hamiltonian path. Hence $H$ has no Hamiltonian
	$x,y$-path. Thus neither exceptional collection is rainbow
	Hamiltonian-connected.
\end{proof}


\section{Concluding Remarks}

For $n\geq3$, the sharp bound for a rainbow Hamiltonian path is
$n^2-n+1$ edges in each graph. If at least one member is connected,
the bound drops to $n^2-2n+3$. Without a connectivity assumption,
prescribing the two endpoints in opposite parts raises the sharp
bound by just one edge, from $n^2-n+1$ to $n^2-n+2$.

At one edge below each of these bounds, we characterize all
exceptional collections. In every such collection, all members
have the same edge set. This gives a simple interpretation in
terms of the union $G=G_1\cup\cdots\cup G_{2n-1}$. Under the
hypotheses of Theorem~\ref{thm:main-connected} or
Theorem~\ref{thm:main-no-connectivity}, a Hamiltonian path in
$G$ guarantees a rainbow Hamiltonian path in $\mathcal G$.
Under the hypotheses of Theorem~\ref{thm:main-Hamilton-connected},
the same conclusion holds for each prescribed pair of endpoints
$x\in X$ and $y\in Y$.

\section*{Funding}
This work is supported by the National Natural Science Foundation of China (Grant Nos. 12371347, 12271337).

\section*{Declarations}

\noindent\textbf{Conflict of interest}
The authors declare that they have no known competing
financial interests or personal relationships that
could have appeared to influence the work reported
in this paper.\\
\noindent\textbf{Data availability}
No data was used for the research described in the article.

\end{document}